\documentclass[10pt]{article}

\usepackage[NumSec]{stylefile_FR}

\newcommand{\AUXstar}[3]{#1\star_{#2}#3}
\newcommand{\AUXequal}[1]{\mathrel{\raisebox{-0.4ex}{$\overset{\smash{\scriptscriptstyle#1}}{=}$}}}

\title{The Shape of Memory: \\ Topological Realization Theory for State-Affine Systems}
\author{B{\'a}lint Dar{\'o}czy\thanks{Institute for Computer Science and Control, Hungarian Research Network, Budapest, Hungary} \qquad Juan-Pablo Ortega\thanks{Division of Mathematical Sciences, School of Physical and Mathematical Sciences, Nanyang Technological University, Singapore} \qquad Mih{\'a}ly Petreczky\thanks{Centre National de la Recherche Scientifique \& Centre de Recherche en Informatique, Signal et Automatique de Lille, University of Lille, France} \qquad Florian Rossmannek$^\dagger$}
\Headings{Dar{\'o}czy, Ortega, Petreczky, Rossmannek}{The Shape of Memory: Topological Realization Theory for State-Affine Systems}

\begin{document}

\maketitle

\begin{abstract}
	State-affine systems occupy a distinguished place in reservoir computing, where they serve as universal approximators of fading memory filters.
Reservoir computing theory works with functionals of semi-infinite input sequences, and in this setting the relevant realizations are stable systems, possibly on infinite-dimensional state spaces.
We develop a realization theory for state-affine systems in this setting.
We show that a functional is the output functional of a stable state-affine system if and only if it has an input forgetting property, and that among its span-reachable stable realizations there is a universal one, which receives a unique morphism from each of them and is unique up to unique isomorphism.
In infinite dimensions, span-reachability and observability no longer suffice for universality, in line with the realization theory of infinite-dimensional linear systems.
When the target space is a Banach space, uniform and exponential versions of the input forgetting property characterize realizability by uniformly stable systems on Banach spaces and by contractive systems, respectively.
Since contraction rates depend on the choice of norm, we construct for contractive systems a regular envelope, an inductive limit of contractive systems on Banach spaces that receives a morphism from every span-reachable contractive realization and is again unique up to unique isomorphism.
As a consequence, echo state networks in the contractive regime admit exact realizations by contractive, in general infinite-dimensional, state-affine systems.
\end{abstract}

\keys{%
realization theory, state-affine systems, infinite-dimensional systems, nonlinear systems, input forgetting property, reservoir computing}


\section{Introduction}

Realization theory asks when an input/output transformation can be represented by a state-space system and how canonical representations can be identified.
This paper solves that problem for state-affine systems (SAS), one of the most fundamental families of nonlinear state-space systems, in a setting where inputs are semi-infinite sequences in discrete time and state spaces are allowed to be infinite-dimensional.
SAS are input/state/output systems in which both the state and the output equations are affine in the state variable, with coefficients that are allowed to depend on the input in an arbitrary fashion, which extends linear and bilinear systems.
The response of a SAS is given by a series of iterated compositions of input-dependent affine maps, which makes it the state-space counterpart of non-commutative power series expansions and of Volterra-type representations of causal maps.
The realization problem for closely related families was intensively studied in the 1970s and 1980s in connection with (bi)linear, polynomial, and general nonlinear systems by Arbib and Manes \cite{ArbibManes1980}, Ehrig and Kreowski \cite{EhrigKreowski1976}, Fliess \cite{Fliess1974, Fliess1981}, Isidori \cite{Isidori1973}, Jakubczyk \cite{Jakubczyk1980}, Sussmann \cite{Sussmann1977}, and Yamamoto \cite{Yamamoto1981, Yamamoto1982} (non-exhaustive list).
The state-affine class itself and its initial realization theory are
due to Sontag \cite{Sontag1979, Sontag1977thesis, SontagPRM1979}.

The goal of this paper is to revisit SAS and their realization theory from a point of view inspired by modern machine learning, in particular reservoir computing.
Therein, a recurrent state-space system with fixed, often randomly generated, internal weights is driven by an input stream, and only a static readout is trained \cite{JaegerHaas2004, LukoJaeger2009, RC6, RC7, RC9}.
The prevalent approach for a formal treatment is to consider functionals that process a semi-infinite input sequence $\Seq{u} = (\ldots,\seq{u}{-1},\seq{u}{0})$ that extends arbitrarily far into the past and assign to it the output of the system at the present time.
This is obtained by letting the initialization time of the system go backward to minus infinity so that the resulting description is independent of the initial condition.
We remark that this framework of functionals is equivalent to that of causal time-invariant filters, which is also common; see \cite[Appendix C]{RC30}.

Realization by minimal systems has already surfaced in the machine learning literature in \cite{RC16} for general recurrent networks.
SAS occupy a distinguished position in reservoir computing, first exhibited in \cite{RC6}, which provides one of the main motivations for this work.
Their importance can be summarized as follows.
First, SAS were shown to be universal approximators in the class of causal, time-invariant, fading memory filters with both deterministic and with almost surely uniformly bounded stochastic inputs \cite{RC6, RC8}.
Second, the papers \cite{RC13, RC19} showed that randomly generated SAS can be understood as finite-dimensional random projections of discrete-time signatures, in the spirit of Johnson-Lindenstrauss dimension reduction.
From this perspective, a realization theory for SAS is also a theory of the memory functionals that can be represented before any finite-dimensional compression or approximation is imposed.
Third, SAS appear naturally as finite-dimensional quantum reservoir computers, which process information by input-dependent quantum channels (completely positive trace preserving maps acting on density matrices) \cite{QRC1}.
Finally, in recent work \cite{PetreczkyORD2026}, we studied the stability of input/output maps and of their minimal realizations in the closely related classes of state-linear, state-affine, linear parameter-varying, and linear switched systems in finite dimensions.
The present paper can be read as the infinite-dimensional counterpart of that circle of ideas.

That a reservoir computer forgets an initial state is the motivation for the common mathematical idealization that deals with functionals of semi-infinite inputs \cite{Jaeger2010}.
This enters the theory as an \textit{input forgetting property (IFP)} of the associated functional \cite{RC32}.
It is this IFP that enables our realization theory for SAS with semi-infinite input sequences.
As we lay out in \cref{app_finite_words}, the IFP is the property that links to the classical theory of finite-word constructions.
Simultaneously, since the IFP involves limiting behaviour as time tends to minus infinity, this warrants a realization theory that takes care of topological considerations, leading to subtleties in infinite-dimensional settings.
This positions our work in between those of Sontag \cite{Sontag1979, Sontag1977thesis, SontagPRM1979} and of Yamamoto \cite{Yamamoto1981, Yamamoto1982}.
One of the most obvious deviations is our construction of a \textit{regular envelope}, in which we focus on uniformly contractive SAS ---  the subclass most relevant to reservoir computing --- but deal simultaneously with increasingly weak contraction rates.
More precisely, we define \textit{regular} SAS as those that are uniformly contractive and whose inhomogenity is bounded, and regular envelopes as inductive limits (see \cref{app_inductive} for the definition) of an increasing sequence of span-reachable regular SAS on Banach spaces that receive morphisms from every span-reachable regular realization of the same functional.
We identify regular envelopes as the natural counterpart of `minimal' systems realizing functionals that forget past inputs exponentially quickly.
In particular, regular envelopes are automatically observable and are uniquely determined by their output functional up to unique isomorphisms; see \cref{prop_envelope_SAS_unique, cor_envelope_obs}.
Whereas the main part of our paper focuses on the explicit realization construction, we explain in \cref{app_category, app_top_obs} the difference between regular envelopes and related systems from previous works.

Relaxing the uniform contraction leads us to study \textit{stable} SAS in which the qualitative behaviour of a contraction appears without a uniform prescribed rate.
From a machine learning point of view, stability is a natural requirement for learning models.
The analysis of stable SAS leads to further discrepancies from the classical works on realization theory.
Although our general idea for the constructive proof follows those of Sontag and Yamamoto, stability positions us in a different subclass of SAS, and the topological and functional analytic details require us to adapt the classical arguments carefully.
The result is the identification of \textit{universal SAS}, which are span-reachable stable systems that receive a morphism from any other span-reachable stable realization of the same output functional.
We show that universal systems, like regular envelopes, are automatically observable and are uniquely determined by their output functional up to unique isomorphisms; see \cref{thrm_univ_SAS_existence, cor_univ_SAS_obs}.
In finite dimensions, universality is shown in \cref{prop_canonical} to coincide with the classical notion of span-canonicality.
In infinite dimensions, our construction of universal systems can be linked to the canonical realizations of \cite{Yamamoto1981}, but we expand the scope to permit non-complete state spaces.
This difference is illustrated in \cref{prop_univ_not_normable}:
when the target space is finite-dimensional, universal systems can never live on infinite-dimensional Banach state spaces, in line with \cite[Section 7]{Yamamoto1982}.
Further related minimal systems are exhibited in \cite{ArbibManes1980} but, like those found in \cite{Yamamoto1981}, these may be unstable.
Our results are thus complementary.
The potential subtleties are further illustrated in \cref{ex_lp}, which exhibits span-reachable, observable, stable systems on $\ell^p$-spaces that are not universal, a state-affine instance of a phenomenon of \cite{BarasEtal1974, Yamamoto1981}.
In \cref{app_top_obs}, we further discuss similarities and differences between universality and topological observability.
We emphasize that the terminology `universal' in this paper is not to be confused with the notion of universal approximation but is instead motivated by a category-theoretical universal property of terminal objects; see \cref{app_category} and the works \cite{ArbibManes1980, EhrigKreowski1976}.

In the second half of the paper, our main realization theorems characterize the functionals that arise from these classes of systems.
\cref{thrm_top_SAS_rep} shows that a functional is the output functional of a stable SAS, equivalently of a universal one, \textit{if and only if} it satisfies the input forgetting property.
This yields a bijective correspondence between universal SAS with outputs and input forgetting functionals in \cref{cor_IFP_univ_SAS}.
\cref{prop_Banach_SAS_rep} shows that boundedness together with a uniform version of the input forgetting property characterizes realizability by uniformly stable systems with bounded inhomogeneous parts, whose state spaces inherit normability or completeness from the target space.
In \cref{app_finite_words}, we make the link with the classical finite-words formulation explicit, which allows the classical Hankel framework, and with it the characterization of realizability by finite-dimensional systems in terms of the finite rank of a Hankel matrix, to be transferred to semi-infinite inputs.
\cref{thrm_reg_SAS_rep} then establishes that, when the target space is a Banach space, realizability by a regular SAS, equivalently by a regular envelope, is equivalent to an exponential uniform input forgetting property, and we illustrate this criterion with contractive systems on complete metric spaces and with echo state networks.
A consequence of this criterion that may come as a surprise to the reservoir computing reader is that echo state networks in the standard contractive regime admit an exact regular SAS realization.
Thus, despite the nonlinearity of the activation function, the output functional of such a network coincides with the output functional of a regular, in general infinite-dimensional, SAS whose dynamics are affine in the state; see \cref{ex_ESN}.
In other words, SAS are not only universal approximators of fading memory filters \cite{RC6, RC8} but exact representations of echo state networks, with the nonlinearity of the activation traded for the dimensionality of the state space.
Finally, \cref{prop_cont_SAS_rep, prop_cont_reg_SAS_rep} in \cref{app_cont_SAS} characterize the functionals realizable by systems with jointly continuous state maps, and \cref{prop_findim_regular} shows that in finite dimensions, with compact input sets, stability together with joint continuity already implies regularity.

\subsection*{Conventions}

We denote by $\Z$ the set of integers, by $\N$ the set of strictly positive integers, $\N_0 := \N \cup \{0\}$, and $\Z_- := \Z \backslash \N$.
The underlying field of all vector spaces can be either the real line $\R$ or the complex plane $\C$ as long as one uses the same field for all vector spaces.
A locally convex space is a locally convex Hausdorff topological vector space.
Whenever we speak of a \textit{subspace} of a vector space, we mean a non-empty \textit{affine} subspace (opposed to a linear subspace).
%\footnote{%
%Throughout, we make implicit use of the following fact.
%An affine subspace $\Xc' \subseteq \Xc$ of a normed space $(\Xc,\norm{\cdot}_{\Xc})$ becomes a normed vector space only after choosing a basepoint $0_{\Xc'} \in \Xc'$ to serve as its origin.
%We use such subspaces only through norms of differences and affine combinations, both of which are independent of this choice:
%$\norm{x'-y'}$ and $\sum_{i=1}^n a_i x_i'$ (where $a_1+\dots+a_n=1$) computed in $\Xc'$ agree with their values in $\Xc$.
%We therefore suppress the basepoint and work with the structure inherited from $\Xc$.}\,%
Throughout the article, we fix a locally convex space $\Yc$, a set $\Uc$, and a subset $\US^- \subseteq \Uc^{\Z_-}$.
Infinite sequences will be denoted with an underscore, for example $\Seq{u} = (\ldots,\seq{u}{-1},\seq{u}{0}) \in \Uc^{\Z_-}$.
We assume that the subset $\US^-$ is strictly backwards-invariant under right-shifts, that is, $\US^- = \{ \Seq{u} \in \Uc^{\Z_-} \colon (\ldots,\seq{u}{-2},\seq{u}{-1}) \in \US^- \}$.
This assumption will be used implicitly many times: it guarantees that $(\Seq{u},u_1,\dots,u_n)$ belongs to $\US^-$ for any $\Seq{u} \in \US^-$ and any finite collection $u_1,\dots,u_n \in \Uc$.
Given a set $\Xc$ and maps $f,g \colon \Xc \times \Uc \rightarrow \Xc$, we denote by $f(\cdot,u) \circ g(\cdot,v)(x)$ the composition $f(g(x,v),u)$.

\section{Topological SAS}

\begin{definition}
	A {\bfi state-affine system (SAS)} is a tuple $(\Xc,f)$ consisting of a locally convex space $\Xc$ and a state map $f \colon \Xc \times \Uc \rightarrow \Xc$ for which $f(\cdot,u) \colon \Xc \rightarrow \Xc$ is a continuous affine function for all $u \in \Uc$.
A {\bfi SAS with outputs (SAS-o)} is a SAS together with a continuous affine transformation $h \colon \Xc \rightarrow \Yc$.
\end{definition}

\begin{definition}
	We call a SAS $(\Xc,f)$ {\bfi stable} if there exists a (necessarily unique) map $H_f \colon \US^- \rightarrow \Xc$ such that $f(\cdot,\seq{u}{0}) \circ \dots \circ f(\cdot,\seq{u}{t+1})(x)$ converges to $H_f(\Seq{u})$ as $t \rightarrow -\infty$ for every $\Seq{u} \in \US^-$ and $x \in \Xc$.
We call $H_f$ the {\bfi state functional} of $(\Xc,f)$.
Given a stable SAS-o $(\Xc,f,h)$, we call $h \circ H_f \colon \US^- \rightarrow \Yc$ its {\bfi output functional}.
\end{definition}

\begin{remark}
\label{rem_stable_SAS_solutions}
	If $(\Xc,f)$ is a stable SAS, then $H_f(\Seq{u}',\seq{u}{t+1},\dots,\seq{u}{0}) = f(\cdot,\seq{u}{0}) \circ \dots \circ f(\cdot,\seq{u}{t+1}) \circ H_f(\Seq{u}')$ for every $\Seq{u},\Seq{u}' \in \US^-$ and $t \in \Z_-$.
\end{remark}

\begin{definition}
\label{def_morphism}
	Given two SAS $(\Xc',f')$ and $(\Xc,f)$, a {\bfi morphism} from $(\Xc',f')$ to $(\Xc,f)$ is a continuous affine map $\rho \colon \Xc' \rightarrow \Xc$ that satisfies $\rho \circ f'(\cdot,u) = f(\cdot,u) \circ \rho$ for all $u \in \Uc$.
If we consider SAS with outputs $(\Xc',f',h')$ and $(\Xc,f,h)$, then a morphism from $(\Xc',f',h')$ to $(\Xc,f,h)$ is additionally required to satisfy $h' = h \circ \rho$.
An {\bfi isomorphism} is a bijective morphism with continuous inverse.
\end{definition}

It is easily verified that the inverse of an isomorphism is also an isomorphism.
In the analysis of morphisms, the control-theoretic notion of \textit{observability} plays an important role.
Another central notion is that of \textit{observability}.
The definition we use is the standard one, which we recall below for convenience.

\begin{definition}
	A SAS-o $(\Xc,f,h)$ is \bfi{observable} if for any two distinct states $x,x' \in \Xc$ there exist finitely many inputs $u_1,\dots,u_n \in \Uc$ (possibly $n=0$) such that $h \circ f(\cdot,u_n) \circ \cdots \circ f(\cdot,u_1)(x) \neq h \circ f(\cdot,u_n) \circ \cdots \circ f(\cdot,u_1)(x')$.
\end{definition}

\begin{remark}
\label{rem_morphism}
	Consider a SAS-o $(\Xc,f,h)$ and a stable SAS-o $(\Xc',f',h')$.
\begin{enumerate}
\item
If there exists a surjective morphism from $(\Xc',f')$ to $(\Xc,f)$, then $(\Xc,f)$ is stable.
In particular, the notion of stability is an invariant under isomorphisms.
\item\label{item_rem_morphism_uniqueness}
If $(\Xc,f)$ is stable and $\rho$ is a morphism from $(\Xc',f')$ to $(\Xc,f)$, then $\rho$ must satisfy $\rho \circ H_{f'} = H_f$.
In particular, the restriction of $\rho$ to the closure of the affine span of $H_{f'}(\US^-)$ is unique.
\item\label{item_rem_morphism_existence}
If $(\Xc,f,h)$ is observable, stable, and has the same output functional as $(\Xc',f',h')$, then there exists a unique affine map $\Xc_0' \rightarrow \Xc$ that behaves like a morphism from $(\Xc_0',f',h')$ to $(\Xc,f,h)$, where $\Xc_0' \subseteq \Xc'$ is the affine span of $H_{f'}(\US^-)$ \cite{Sontag1979}.
The map may fail to be continuous, however, in which case it is not a genuine morphism; see \cref{ex_lp}.
\end{enumerate}
\end{remark}

The classical notion \cite{Sontag1979} of a \textit{span-reachable} SAS $(\Xc,f)$ stipulates that $\Xc$ equals the affine span of $\{ f(\cdot,\seq{u}{0}) \circ \dots \circ f(\cdot,\seq{u}{t+1})(x) \colon \Seq{u} \in \US^-,\, t \in \Z_- \}$ for some distinguished initial state $x \in \Xc$.
For clarity, we refer to this original notion as \textit{algebraic span-reachability}.
Below, we introduce our adapted working definition, which crucially differs from the classical one by invoking limits of elements from the affine span; see \cref{lem_span_reach} for the exact analogy.
This difference only comes into play on infinite-dimensional state spaces since every subspace is automatically closed in finite dimensions.
On the other hand, closures of subspaces are considered in \cite{Yamamoto1981} under the name \textit{quasi-reachability} but we stress that linearity is baked into the input space in that work and precludes the need to take spans.\footnote{%
It could have been fitting to use the terminology `quasi-span-reachable' in our definition in line with \cite{Sontag1979, Yamamoto1981} but we refrain from overbearing compounds.
}

\begin{definition}
	Given a SAS $(\Xc,f)$, a subspace $\Xc' \subseteq \Xc$ is {\bfi invariant} if $f(\Xc' \times \Uc) \subseteq \Xc'$.
We call $(\Xc,f)$ {\bfi span-reachable} if $\Xc$ contains no proper, closed, invariant subspaces.
\end{definition}

\begin{lemma}
\label{lem_span_reach}
	Given a SAS $(\Xc,f)$, the statements \cref{item_lem_span_reach_def}, \cref{item_lem_span_reach_morph}, and \cref{item_lem_span_reach_gen} below are equivalent, and they are further equivalent to statement \cref{item_lem_span_reach_min} if the SAS is stable.
\begin{enumerate}
\item\label{item_lem_span_reach_def}
The SAS $(\Xc,f)$ is span-reachable.
\item\label{item_lem_span_reach_morph}
For any SAS $(\Xc',f')$, any morphism $\rho$ from $(\Xc',f')$ to $(\Xc,f)$ has a dense range.
\item\label{item_lem_span_reach_gen}
$\Xc$ is the closure of the affine span of $\{ f(\cdot,\seq{u}{0}) \circ \dots \circ f(\cdot,\seq{u}{t+1})(x) \colon \Seq{u} \in \US^-,\, t \in \Z_- \}$ for any $x \in \Xc$.
\item\label{item_lem_span_reach_min}
$\Xc$ is the closure of the affine span of $H_f(\US^-)$.
\end{enumerate}
\end{lemma}

\begin{proof}
	`\cref{item_lem_span_reach_def}$\implies$\cref{item_lem_span_reach_morph}':
It suffices to note that the closure of $\rho(\Xc')$ is an invariant subspace of $\Xc$.
`\cref{item_lem_span_reach_morph}$\implies$\cref{item_lem_span_reach_gen}':
Fix $x \in \Xc$, and abbreviate $f_{t,\Seq{u}} := f(\cdot,\seq{u}{0}) \circ \dots \circ f(\cdot,\seq{u}{t+1})$.
The restriction of $f$ to the affine span of $\{ f_{t,\Seq{u}}(x) \colon \Seq{u} \in \US^-,\, t \in \Z_- \}$ defines a SAS $(\Xc',f)$, and its inclusion into $\Xc$ is a morphism.
`\cref{item_lem_span_reach_gen}$\implies$\cref{item_lem_span_reach_def}':
If $\Xc' \subseteq \Xc$ is an invariant subspace, then it contains the affine span of $\{ f_{t,\Seq{u}}(x) \colon \Seq{u} \in \US^-,\, t \in \Z_- \}$ for any fixed $x \in \Xc'$.
`\cref{item_lem_span_reach_def}$\implies$\cref{item_lem_span_reach_min}':
If the SAS is stable, then $H_f$ is well-defined, and the closure of the affine span of $H_f(\US^-)$ is an invariant subspace.
`\cref{item_lem_span_reach_min}$\implies$\cref{item_lem_span_reach_def}':
Suppose for contradiction there exists a proper, closed, invariant subspace $\Xc' \subseteq \Xc$.
By hypothesis, there exists an affine combination $\sum_{i=1}^n \alpha_i H_f(\Seq{u}^i) \in \Xc \backslash \Xc'$.
By stability, $H_f(\Seq{u}^i) = \lim_{t \rightarrow -\infty} f_{t,\Seq{u}^i}(x)$ for any fixed $x \in \Xc'$.
But since $\Xc'$ is closed and invariant, the sequence $(\sum_{i=1}^n \alpha_i f_{t,\Seq{u}^i}(x))_{t \in \Z_-}$ can have accumulation points only in $\Xc'$, a contradiction.
\end{proof}

Let us briefly recall the classical case in finite dimensions to motivate our next definition.
In the algebraic framework of \cite{Sontag1979}, a finite-dimensional SAS has minimal dimension among all SAS with the same response map if and only if it is algebraically span-reachable and receives a morphism from any other algebraically span-reachable algebraic SAS with the same response map.

\begin{definition}
\label{def_univ_SAS}
	We call a SAS-o $(\Xc,f,h)$ {\bfi universal}\,\footnote{%
We chose the terminology `universal' because universal SAS-o satisfy a category-theoretical universal property; see \cref{app_category}, in which we also explain the connection to systems known as `terminal'.}\,%
if it is span-reachable, stable, and for any other span-reachable stable SAS-o $(\Xc',f',h')$ with the same output functional there exists a morphism from $(\Xc',f',h')$ to $(\Xc,f,h)$.
\end{definition}

\begin{proposition}
\label{prop_univ_SAS_unique}
	A universal SAS-o is uniquely determined by its output functional up to unique isomorphisms.
\end{proposition}

\begin{proof}
	Suppose $(\Xc,f,h)$ and $(\Xc',f',h')$ are two universal SAS-o with the same output functional.
By definition, there exists a morphism $\rho$ from $(\Xc',f',h')$ to $(\Xc,f,h)$.
By \cref{rem_morphism}.\cref{item_rem_morphism_uniqueness}, $\rho$ is uniquely determined on $H_{f'}(\US^-)$.
Since $\rho$ is continuous and affine, this uniqueness extends to the closure of the affine span of $H_{f'}(\US^-)$, which equals $\Xc'$ by span-reachability.
By symmetry of the argument, there is another unique morphism $\rho'$ from $(\Xc,f,h)$ to $(\Xc',f',h')$.
Then, $\rho \circ \rho'$ is a morphism from $(\Xc,f,h)$ to itself.
As before, $\rho \circ \rho'$ is uniquely determined on the closure of the affine span of $H_f(\US^-)$, that is, on $\Xc$.
Since the identity is another morphism from $(\Xc,f,h)$ to itself, we conclude that $\rho \circ \rho'$ is the identity.
By symmetry, $\rho' \circ \rho$ is the identity on $\Xc'$, which proves that $\rho$ is an isomorphism.
\end{proof}

\begin{remark}
\label{rem_univ_SAS_unique}
	Consider a universal SAS-o $(\Xc,f,h)$ and a morphism $\rho$ from a span-reachable stable SAS-o $(\Xc',f',h')$ with the same output functional to $(\Xc,f,h)$.
The morphism $\rho$ is unique by the arguments from the previous proof.
Knowing that $(\Xc,f,h)$ is uniquely determined by its output functional up to unique isomorphisms, it will become evident later that $\rho$ is injective if and only if $(\Xc',f',h')$ is observable; see \eqref{eq_pf_thrm_top_SAS_rep_morphism} in the proof of \cref{thrm_top_SAS_rep}.
\end{remark}

Our notion of universality is the topological counterpart of the classical notion of \textit{span-canonicality}, which combines algebraic span-reachability and observability.
In the purely algebraic case, once a SAS-o is given, one concludes the existence of a span-canonical SAS-o with the same response map by a (dual) reduction; see \cite[Remark 1.9]{Sontag1979}.
In our topological framework, the proof of existence of universal representatives requires a refinement of the classical argument.
We postpone the proof of \cref{thrm_univ_SAS_existence} to later; see \cref{thrm_top_SAS_rep}.

\begin{theorem}
\label{thrm_univ_SAS_existence}
	Given any stable SAS-o, there exists an observable universal SAS-o with the same output functional.
\end{theorem}

\begin{remark}
\label{rem_univ_SAS_existence}
	The state space of the universal SAS-o that we construct later in the proof of \cref{thrm_univ_SAS_existence} is a subspace of the vector space of functions $\US^- \times \Z_- \rightarrow \Yc$, endowed with the topology of point-wise convergence.
\end{remark}

Since we noted in \cref{prop_univ_SAS_unique} that universal SAS-o with the same output functional are isomorphic, the observability of the universal SAS-o from \cref{thrm_univ_SAS_existence} carries over to any other universal SAS-o.

\begin{corollary}
\label{cor_univ_SAS_obs}
	Any universal SAS-o is observable.
\end{corollary}

We will see later in \cref{ex_lp} that there are span-reachable, observable, stable SAS-o that are not universal.
This highlights the difference between span-canonicality in the theory of purely algebraic SAS-o and universality in the theory of topological SAS-o, which has been noted previously in a continuous-time setup \cite{Yamamoto1981}.
This difference should vanish for finite-dimensional systems since any finite-dimensional vector space carries a unique locally convex structure and any affine map becomes automatically continuous.
We verify this formally in the next two results.
In particular, \cref{lem_univ_fin_dim} draws the connection to the notion of \textit{minimality} from the literature on finite-dimensional systems \cite[Theorem 1.13]{Sontag1979}.

\begin{lemma}
\label{lem_univ_fin_dim}
	Suppose $(\Xc,f,h)$ is a universal SAS-o and $(\Xc',f',h')$ is a stable SAS-o with the same output functional.
If $\Xc'$ is finite-dimensional, then $\dim(\Xc) \leq \dim(\Xc')$.
In particular, a universal SAS-o has the minimal dimension among all finite-dimensional SAS-o with the same output functional.
\end{lemma}

\begin{proof}
	Let $\Xc_0' \subseteq \Xc'$ denote the closure of the affine span of $H_{f'}(\US^-)$.
By the definition of universality, there exists a morphism $\rho$ from the restriction $(\Xc_0',f',h')$ to $(\Xc,f,h)$.
Then, $\rho(\Xc_0')$ is dense by \cref{lem_span_reach} and closed since $\Xc'$ is finite-dimensional.
Thus, $\rho$ is surjective.
\end{proof}

\begin{proposition}
\label{prop_canonical}
	A finite-dimensional SAS-o is universal if and only if it is span-reachable, observable, and stable.
\end{proposition}

\begin{proof}
	One direction follows from \cref{cor_univ_SAS_obs}.
Conversely, suppose $(\Xc',f',h')$ is a finite-dimensional, span-reachable, observable, stable SAS-o.
Let $(\Xc,f,h)$ be an observable universal SAS-o with the same output functional, which exists by \cref{thrm_univ_SAS_existence} and is finite-dimensional by \cref{lem_univ_fin_dim}.
By universality, there exists a morphism from $(\Xc',f',h')$ to $(\Xc,f,h)$.
This morphism is injective by \cref{rem_univ_SAS_unique}, and it is surjective by \cref{lem_span_reach} and finite-dimensionality.
The latter guarantees the inverse to be also continuous.
Thus, $(\Xc',f',h')$ is isomorphic to $(\Xc,f,h)$.
\end{proof}

We conclude this section with the observation that if the target space is finite-dimensional, then so is a universal SAS-o if and only if its state space is normable.

\begin{proposition}
\label{prop_univ_not_normable}
	If $\Yc$ is finite-dimensional, then any universal SAS-o with a normable state space is finite-dimensional.
\end{proposition}

\begin{proof}
	Since any two universal SAS-o with the same output functional are isomorphic, we may consider the universal SAS-o $(\Xc,f,h)$ supplied by \cref{thrm_univ_SAS_existence}.
By \cref{rem_univ_SAS_existence}, $\Xc$ is a subspace of the vector space of functions $\US^- \times \Z_- \rightarrow \Yc$, endowed with the topology of point-wise convergence.
Since $\Xc$ is assumed normable, there exists a non-empty, bounded, open set $\Oc_{\Xc} \subseteq \Xc$.
By the nature of the topology of point-wise convergence, there exist a finite set $Z \subseteq \US^- \times \Z_-$ and a non-empty open set $\Oc_{\Yc} \subseteq \Yc$ such that $\Oc_{\Xc}$ contains $\mathrm{ev}_Z^{-1}(\Oc_{\Yc}^n)$, where $n = \#Z$ and $\mathrm{ev}_Z \colon \Xc \rightarrow \Yc^n$ is the evaluation map $x \mapsto (x(z))_{z \in Z}$.
This evaluation map must be injective for if it were not, then there would exist some non-zero element $x_0 \in \Xc$ vanishing on $Z$ whose one-dimensional linear span would be contained in $\Oc_{\Xc} - \mathrm{ev}_Z^{-1}(\Oc_{\Yc}^n)$, contradicting the boundedness of $\Oc_{\Xc}$.
In particular, the evaluation map algebraically embeds $\Xc$ in the finite-dimensional space $\Yc^n$.
\end{proof}

\cref{prop_univ_not_normable} indicates that universal SAS-o are not entirely suitable counterparts of minimal SAS-o in the finite-dimensional case.
In the next section, we propose another category of SAS-o that still have properties similar to minimal SAS-o and which admit normable state spaces.

\section{Regular SAS}

Many examples of SAS that arise in applications are of a particular nature:
they are contractive in the state variable with respect to some norm.
We study these systems more carefully in this section.

\begin{definition}
	We call a SAS $(\Xc,f)$ {\bfi contractive} if there exist a complete norm $\norm{\cdot}_{\Xc}$ on $\Xc$ inducing its topology and a constant $\beta \in (0,1)$ such that $\norm{f(x,u)-f(x',u)}_{\Xc} \leq \beta \norm{x-x'}_{\Xc}$ for all $u \in \Uc$ and $x,x' \in \Xc$;
and we call $(\Xc,f)$ {\bfi regular} if it is contractive and $f(\{0\} \times \Uc)$ is bounded.
\end{definition}

\begin{remark}
\label{rem_reg_SAS}
	A regular SAS $(\Xc,f)$ is stable, and its state functional is bounded.
Writing $f(x,u) = A_u(x) + b_u$ with linear maps $A_u \colon \Xc \rightarrow \Xc$ and vectors $b_u \in \Xc$, the state functional takes the explicit form
\begin{equation*}
	H_f(\Seq{u})
	= \sum_{s \in \Z_-} A_{\seq{u}{0}} \circ \cdots \circ A_{\seq{u}{s+1}}(b_{\seq{u}{s}}).
\end{equation*}
\end{remark}

The defining property of a universal SAS-o is that it admits morphisms from other SAS-o with the same output functional: one may think of this as a \textit{minimality} condition.
In the context of regular SAS-o, we would like to relax the condition so that only morphisms from other regular SAS-o need exist.
Thus, we seek an invariant subspace $\Xc_0 \subseteq \Xc$ of a universal SAS-o $(\Xc,f,h)$ such that for any other span-reachable regular SAS-o $(\Xc',f',h')$ with the same output functional there exists a morphism from $(\Xc',f',h')$ to $(\Xc_0,f,h)$.
With the exception of the finite-dimensional case, \cref{prop_univ_not_normable} tells us that $\Xc_0$ will not be normable with the topology inherited from $\Xc$.
In fact, we find ourselves unable to specify such a characteristic subspace $\Xc_0$ and a choice of topology on $\Xc_0$ that makes it normable.\footnote{%
In other words, the category of regular SAS-o is not as well-behaved as the category of stable SAS-o; see \cref{app_category}.} %
To admit morphisms from other regular SAS-o while maintaining uniqueness up to isomorphisms, we propose the following definition.

\begin{definition}
	A {\bfi regular envelope} is a stable SAS-o $(\Xc,f,h)$ that admits nested subspaces $\Xc_1 \subseteq \Xc_2 \subseteq \dots$, where each inclusion $\Xc_n \hookrightarrow \Xc_{n+1}$ is continuous, such that
\begin{enumerate}
\item
$\Xc = \bigcup_{n \in \N} \Xc_n$ carries the finest locally convex topology for which each inclusion $\Xc_n \hookrightarrow \Xc$ is continuous;
\item
$\Xc_n$ is invariant, and $(\Xc_n,f)$ is a span-reachable regular SAS for all $n \in \N$;
\item
for any span-reachable regular SAS-o $(\Xc',f',h')$ with the same output functional as $(\Xc,f,h)$, there exist an $n \in \N$ and a morphism from $(\Xc',f',h')$ to $(\Xc_n,f,h)$.
\end{enumerate}
\end{definition}

\begin{lemma}
\label{lem_envelope_span_reach}
	A regular envelope is span-reachable.
\end{lemma}

\begin{proof}
	Let $(\Xc,f,h)$ be a regular envelope with corresponding invariant subspaces $(\Xc_n)_{n \in \N}$.
If $\Xc' \subseteq \Xc$ is a closed invariant subspace, then $\Xc_n \cap \Xc'$ is eventually non-empty and closed as a subspace of $\Xc_n$, in which case, by span-reachability of $(\Xc_n,f)$, we have $\Xc_n \cap \Xc' = \Xc_n$, and finally $\Xc = \bigcup_{n \in \N} \Xc_n \subseteq \Xc'$.
\end{proof}

\begin{lemma}
\label{lem_envelope_sub_functional}
	Suppose $(\Xc,f,h)$ is a regular envelope with corresponding invariant subspaces $(\Xc_n)_{n \in \N}$.
Then, the state functional of $(\Xc_n,f)$ agrees with the state functional of $(\Xc,f)$ for all $n \in \N$.
\end{lemma}

\begin{proof}
	Fix $n \in \N$, $x \in \Xc_n$, and $\Seq{u} \in \US^-$.
Abbreviate $f_{t,\Seq{u}} := f(\cdot,\seq{u}{0}) \circ \dots \circ f(\cdot,\seq{u}{t+1})$.
Since $(\Xc_n,f)$ is stable by \cref{rem_reg_SAS}, $f_{t,\Seq{u}}(x)$ converges in $\Xc_n$ to $H_{f|_{\Xc_n}}(\Seq{u})$ as $t \rightarrow -\infty$.
Since the inclusion $\Xc_n \hookrightarrow \Xc$ is continuous, this convergence also holds in $\Xc$.
But since $(\Xc,f)$ is stable, $f_{t,\Seq{u}}(x)$ also converges in $\Xc$ to $H_f(\Seq{u})$ as $t \rightarrow -\infty$.
Thus, $H_f(\Seq{u}) = H_{f|_{\Xc_n}}(\Seq{u})$.
\end{proof}

\begin{remark}
	If $\Yc$ is finite-dimensional, then one can extend the arguments from the proof of \cref{prop_univ_not_normable} to show that any regular envelope that is universal is finite-dimensional;
equivalently, an infinite-dimensional regular envelope cannot be universal.
\end{remark}

\begin{remark}
\label{rem_envelope_inductive_limit}
	We will use the following fact (see \cref{app_inductive}).
An affine map $\rho \colon \Xc \rightarrow \Vc$ from a regular envelope $(\Xc,f,h)$ into a locally convex space $\Vc$ is continuous if and only if its restriction $\rho|_{\Xc_n} \colon \Xc_n \rightarrow \Vc$ to the subspace $\Xc_n \subseteq \Xc$ coming from the definition of a regular envelope is continuous for all $n \in \N$.
\end{remark}

Whereas it is straightforward to deduce that universal SAS-o are uniquely determined by their output functional up to unique isomorphisms, we have to work a bit harder to establish the same for regular envelopes.

\begin{proposition}
\label{prop_envelope_SAS_unique}
	A regular envelope is uniquely determined by its output functional up to unique isomorphisms.
\end{proposition}

\begin{proof}
	Suppose $(\Xc,f,h)$ and $(\Xc',f',h')$ are two regular envelopes with the same output functional.
Let $\Xc_1 \subseteq \Xc_2 \subseteq \dots$ and $\Xc'_1 \subseteq \Xc'_2 \subseteq \dots$ be the corresponding invariant subspaces.
By definition, for all $n \in \N$ there exist some $k_n \in \N$ and a morphism $\rho_n \colon \Xc'_n \rightarrow \Xc_{k_n}$ from $(\Xc'_n,f',h')$ to $(\Xc_{k_n},f,h)$.
In fact, we may take $k_n$ to be minimal among all integers $\geq n$ for which such a morphism exists.
This minimality ensures that $k_n \leq k_{n+1}$ since the restriction $\rho_{n+1} \colon \Xc'_n \rightarrow \Xc_{k_{n+1}}$ is a morphism from $(\Xc'_n,f',h')$ to $(\Xc_{k_{n+1}},f,h)$.
Since $\rho_n$ is unique by \cref{rem_morphism}.\cref{item_rem_morphism_uniqueness} and \cref{lem_span_reach}, we must have $\rho_n = \rho_{n+1}|_{\Xc'_n}$.
By \cref{rem_envelope_inductive_limit}, the maps $\rho_n$ therefore define a morphism $\rho \colon \Xc'\rightarrow \Xc$ from $(\Xc',f',h')$ to $(\Xc,f,h)$.
Conversely, for all $n \in \N$ there exist a minimal $l_n \geq n$ and a morphism $\rho'_n \colon \Xc_n \rightarrow \Xc'_{l_n}$ from $(\Xc_n,f,h)$ to $(\Xc'_{l_n},f',h')$.
By the same arguments as before, we have $\rho'_n = \rho'_{n+1}|_{\Xc_n}$, and we obtain a morphism $\rho' \colon \Xc \rightarrow \Xc'$ from $(\Xc,f,h)$ to $(\Xc',f',h')$.
We show that $\rho$ and $\rho'$ are inverses to each other.
The map $\rho'_{k_n} \circ \rho_n$ is a morphism from $(\Xc'_n,f',h')$ to $(\Xc'_{l_{k_n}},f',h')$.
By uniqueness of the morphism, we know that $\rho'_{k_n} \circ \rho_n$ is the inclusion map $\Xc'_n \hookrightarrow \Xc'_{l_{k_n}}$.
Thus, $\rho'$ is a left-inverse to $\rho_n$ for all $n \in \N$ and, hence, a left-inverse to $\rho$.
A symmetric argument shows that $\rho$ is a left-inverse to $\rho'$.
The isomorphism $\rho$ is unique by \cref{rem_morphism}.\cref{item_rem_morphism_uniqueness} and \cref{lem_envelope_span_reach}.
\end{proof}

\begin{theorem}
\label{thrm_envelope_existence}
	Suppose $\Yc$ is Banach.
Given any regular SAS-o, there exists an observable regular envelope with the same output functional.
\end{theorem}

We postpone the proof of \cref{thrm_envelope_existence} to later; see \cref{thrm_reg_SAS_rep}.
Analogous to \cref{cor_univ_SAS_obs}, observability of the regular envelope from \cref{thrm_envelope_existence} carries over to any other regular envelope by \cref{prop_envelope_SAS_unique}.

\begin{corollary}
\label{cor_envelope_obs}
	Suppose $\Yc$ is Banach.
Any regular envelope is observable.
\end{corollary}

We conclude this section with an explicit example illustrating that, except in the finite-dimensional case (\cref{prop_canonical}), a span-reachable, observable, regular SAS-o is not necessarily a regular envelope, nor universal.
This example bears resemblance to an example studied in \cite[Section III]{BarasEtal1974} and \cite[Section 6]{Yamamoto1981}.

\begin{example}
\label{ex_lp}
	Let $\Xc_p := \ell^p(\R)$ denote the $\ell^p$-space on $\R$ with norm $\norm{\Seq{z}}_p = ( \sum_{l \in \N} \abs{\seq{z}{l}}^p )^{1/p}$ for $p \in [1,\infty)$.
Let $(e_l)_{l \in \N} \subseteq \Xc_p$ denote the canonical Schauder basis of $\Xc_p$, and denote by $e_0 \in \Xc_p$ the zero-sequence.
Fix a scalar $\lambda \in (0,1)$, and consider the linear map $A \colon \Xc_p \rightarrow \Xc_p$ given by
\begin{equation*}
	A(\Seq{z})
	= \left( \tfrac{1}{2}(\seq{z}{1}+\seq{z}{2}) , \tfrac{\lambda}{2}(\seq{z}{2}+\seq{z}{3}) , \tfrac{\lambda^2}{2}(\seq{z}{3}+\seq{z}{4}) ,\ldots \right) \! .
\end{equation*}
Take a bounded collection $(b_u)_{u \in [0,1]} \subseteq \Xc_p$ such that for every $l \in \N_0$ we have $b_{u_l} = e_l$ for some $u_l \in [0,1]$.
Consider the SAS-o $(\Xc_p,f,h)$ with state map $f \colon \Xc_p \times [0,1] \rightarrow \Xc_p$, $(\Seq{z},u) \mapsto A(\Seq{z}) + b_u$ and output map $h \colon \Xc_p \rightarrow \R$, $\Seq{z} \mapsto \seq{z}{1}$, the projection onto the first coordinate.
Then, $(\Xc_p,f,h)$ is span-reachable, observable, and regular, but neither universal nor a regular envelope.
This shows that the notion of a span-canonical SAS that we recovered in the finite-dimensional case in \cref{prop_canonical} is strictly weaker in the infinite-dimensional case than universality or being a regular envelope.

To see that $(\Xc_p,f,h)$ is indeed span-reachable, observable, and regular, but neither universal nor a regular envelope, first note that regularity is evident from the operator norm of $A$ being bounded by $(\tfrac{1+\lambda^p}{2})^{1/p}$.
By \cref{lem_span_reach}, span-reachability is equivalent to density of the affine span of $H_f(\US^-)$, which we denote by $\Xc_0$.
We show by induction that $(e_l)_{l \in \N_0} \subseteq \Xc_0$.
Let $\Seq{u}^l \in [0,1]^{\Z_-}$ be the input sequence that is constantly $u_l$.
Then, $e_0 = H_f(\Seq{u}^0) \in \Xc_0$.
For the induction step, note that $H_f(\Seq{u}^l)$ for $l \geq 1$ is the unique fixed point of the map $f(\cdot,u_l)$.
This forces the entries in positions $l+1,l+2,\ldots$ in $H_f(\Seq{u}^l)$ to be zero and the entry in position $l$ to be non-zero (more precisely, $H_f(\Seq{u}^l)_l = 2/(2-\lambda^{l-1})$).
Thus, $e_l$ is an affine combination of $H_f(\Seq{u}^l)$ and $e_0,\dots,e_{l-1}$, which belong to $\Xc_0$ by the induction hypothesis.
This concludes span-reachability.
Observability is straightforward to show:
if $\Seq{z} \neq \Seq{z}'$, then take the smallest $l \in \N$ with $\seq{z}{l} \neq \seq{z}{l}'$ and note that $h \circ f(\cdot,u_0)^{l-1}(\Seq{z}) \neq h \circ f(\cdot,u_0)^{l-1}(\Seq{z}')$.
An application of \cref{prop_univ_not_normable} shows that $(\Xc_p,f,h)$ is not universal, but the argument below for the regular envelope also gives a direct proof that $(\Xc_p,f,h)$ cannot be universal.
To see that $(\Xc_p,f,h)$ is not a regular envelope, we argue by contradiction.
If it were, then there would exist a morphism $\rho \colon \Xc_q \rightarrow \Xc_p$ from $(\Xc_q,f,h)$ to $(\Xc_p,f,h)$ for any fixed $q > p$ since the output functional of $(\Xc_p,f,h)$ does not depend on $p$ (this follows from the fact that $\Xc_1$ is an invariant subspace of $\Xc_p$).
If $\iota \colon \Xc_p \hookrightarrow \Xc_q$ denotes the inclusion, then $\iota \circ \rho$ is a morphism from $(\Xc_q,f,h)$ to itself.
Since the identity is the unique such morphism by \cref{rem_morphism}.\cref{item_rem_morphism_uniqueness} and \cref{lem_span_reach}, we have found that $\rho$ is a continuous right-inverse to $\iota$, whose existence is a contradiction.
This contradiction also demonstrates that the map in \cref{rem_morphism}.\cref{item_rem_morphism_existence} is, in general, not continuous and, in this case, not a genuine morphism.
If we let $\Xc := \bigcup_{p \in [1,\infty)} \Xc_p$ be the inductive limit (see \cref{app_inductive}), then $f$ and $h$ extend to define a SAS-o on $\Xc$.
We conjecture that $\Xc$ is not normable and that $(\Xc,f,h)$ is a regular envelope.
\end{example}

\section{Realization theory for topological SAS}

In this section, we give a complete characterization of output functionals of stable SAS-o by establishing a certain input forgetting property as a necessary and sufficient condition.
We point out that the proof of \cref{thrm_top_SAS_rep} below includes a proof of \cref{thrm_univ_SAS_existence}.

\begin{definition}
	A map $H \colon \US^- \rightarrow \Yc$ is said to have the {\bfi input forgetting property (IFP)} if the difference $H(\Seq{u}',\seq{u}{t+1},\dots,\seq{u}{0}) - H(\Seq{u})$ converges to zero as $t \rightarrow -\infty$ for every $\Seq{u},\Seq{u}' \in \US^-$.
\end{definition}

\begin{theorem}
\label{thrm_top_SAS_rep}
	A map $H \colon \US^- \rightarrow \Yc$ has the IFP if and only if it is the output functional of a stable SAS-o if and only if it is the output functional of a universal SAS-o.
\end{theorem}

\begin{proof}
	It follows from \cref{rem_stable_SAS_solutions} that the output functional of a stable SAS-o has the IFP.
Conversely, suppose $H$ has the IFP.
We will first construct a stable SAS-o with output functional $H$ and then a universal one.
Throughout this proof, we fix some element $\Seq{u}^* \in \US^-$, and we abbreviate $\AUXstar{\Seq{u}'}{t}{\Seq{u}} := (\Seq{u}',\seq{u}{t+1},\dots,\seq{u}{0}) \in \US^-$.
Note that $\AUXstar{}{t}{}$ is not distributive but satisfies $\AUXstar{(\AUXstar{\Seq{u}''}{s}{\Seq{u}'})}{t}{\Seq{u}} \AUXequal{(\Delta)} \AUXstar{\Seq{u}''}{t+s}{(\AUXstar{\Seq{u}'}{t}{\Seq{u}})}$.
Now, let $\Xc_c$ be the locally convex space of functions $x \colon \US^- \times \Z_- \rightarrow \Yc$ that satisfy \cref{item_pf_thrm_top_SAS_rep_causal} and \cref{item_pf_thrm_top_SAS_rep_limit} below, endowed with the topology of point-wise convergence.
\begin{enumerate}
\FRitem{P1}\label{item_pf_thrm_top_SAS_rep_causal}
$x(\AUXstar{\Seq{u}'}{t}{\Seq{u}},t) = x(\AUXstar{\Seq{u}''}{t}{\Seq{u}},t)$ for every $\Seq{u},\Seq{u}',\Seq{u}'' \in \US^-$ and $t \in \Z_-$.
\FRitem{P2}\label{item_pf_thrm_top_SAS_rep_limit}
$x(\AUXstar{\Seq{u}'}{t}{\Seq{u}},t+s)$ converges to zero as $t \rightarrow -\infty$ for every $\Seq{u},\Seq{u}' \in \US^-$ and $s \in \Z_-$.
\end{enumerate}
For any $u \in \Uc$, let $b_u \colon \US^- \times \Z_- \rightarrow \Yc$ be the function $b_u(\Seq{u},t) := H(\AUXstar{(\Seq{u}^*,u)}{t}{\Seq{u}}) - H(\AUXstar{\Seq{u}^*}{t}{\Seq{u}})$.
These functions belong to $\Xc_c$ by the IFP of $H$ and ($\Delta$).
Consider the state-affine map $f \colon \Xc_c \times \Uc \rightarrow \Xc_c$ given by $f(x,u) := (\Seq{u},t) \mapsto x(\AUXstar{(\Seq{u}^*,u)}{t}{\Seq{u}},t-1) + b_u(\Seq{u},t)$.
It is clear that $f(\cdot,u)$ is continuous for each fixed $u \in \Uc$.
We claim that the SAS $(\Xc_c,f)$ is stable with state functional $H_f \colon \US^- \rightarrow \Xc_c$ given by $H_f(\Seq{u}') := (\Seq{u},t) \mapsto H(\AUXstar{\Seq{u}'}{t}{\Seq{u}}) - H(\AUXstar{\Seq{u}^*}{t}{\Seq{u}})$.
Abbreviate $f_{s,\Seq{u}'} := f(\cdot,\seq{u}{0}') \circ \dots \circ f(\cdot,\seq{u}{s+1}')$.
By \cref{item_pf_thrm_top_SAS_rep_causal}, an induction over $s \in \Z_-$ shows that
\begin{equation*}
	f_{s,\Seq{u}'}(x)(\Seq{u},t)
	= x( \AUXstar{(\AUXstar{\Seq{u}^*}{s}{\Seq{u}'})}{t}{\Seq{u}} , t+s ) + \sum_{r=s+1}^0 b_{\seq{u}{r}'}( \AUXstar{(\AUXstar{\Seq{u}^*}{r}{\Seq{u}'})}{t}{\Seq{u}} , t+r ).
\end{equation*}
The sum on the right hand side is telescopic and equal to $H(\AUXstar{(\AUXstar{\Seq{u}^*}{s}{\Seq{u}'})}{t}{\Seq{u}}) - H(\AUXstar{\Seq{u}^*}{t}{\Seq{u}})$.
Then, by ($\Delta$),
\begin{equation}
\label{eq_pf_thrm_top_SAS_rep_diff}
	f_{s,\Seq{u}'}(x) - H_f(\Seq{u}')
	= (\Seq{u},t) \mapsto x( \AUXstar{\Seq{u}^*}{t+s}{(\AUXstar{\Seq{u}'}{t}{\Seq{u}})} , t+s ) + H(\AUXstar{\Seq{u}^*}{t+s}{(\AUXstar{\Seq{u}'}{t}{\Seq{u}})}) - H(\AUXstar{\Seq{u}'}{t}{\Seq{u}}).
\end{equation}
Thus, \cref{item_pf_thrm_top_SAS_rep_limit} and the IFP of $H$ show that $(\Xc_c,f)$ is stable with state functional $H_f$.
With the continuous affine output transformation $h \colon \Xc_c \rightarrow \Yc$ given by $h(x) := x(\Seq{u}^*,0) + H(\Seq{u}^*)$, we arrive at a stable SAS-o $(\Xc_c,f,h)$ with output functional $h \circ H_f = H$.
This SAS-o is observable:
if $x,x' \in \Xc_c$ satisfy $x(\Seq{u},t) \neq x'(\Seq{u},t)$ for some $\Seq{u} \in \US^-$ and $t \in \Z_-$, then $h \circ f_{t,\Seq{u}}(x) - h \circ f_{t,\Seq{u}}(x') \neq 0$, that is, $x$ and $x'$ are distinguishable in time $\abs{t}$.
Let $\Xc \subseteq \Xc_c$ be the closure of the affine span of $H_f(\US^-)$.
We claim that the restriction $(\Xc,f,h)$ is universal.
Span-reachability holds by construction and \cref{lem_span_reach}.
Let $(\Xc',f',h')$ be another span-reachable stable SAS-o with output functional $H$.
It is straightforward to verify that the affine map $\rho \colon \Xc' \rightarrow \Xc_c$ given by
\begin{equation}
\label{eq_pf_thrm_top_SAS_rep_morphism}
	\rho(x)
	:= (\Seq{u},t) \mapsto h' \circ f'_{t,\Seq{u}}(x) - H(\AUXstar{\Seq{u}^*}{t}{\Seq{u}})
\end{equation}
defines a morphism from $(\Xc',f',h')$ to $(\Xc_c,f,h)$.
We know from span-reachability that $\rho(\Xc')$ is contained in the closure of the affine span of $\rho \circ H_{f'}(\US^-) = H_f(\US^-)$, that is, $\rho(\Xc') \subseteq \Xc$.
\end{proof}

Together with the uniqueness up to unique isomorphisms of universal SAS-o with a given output functional from \cref{prop_univ_SAS_unique}, we arrive at the following characterization.

\begin{corollary}
\label{cor_IFP_univ_SAS}
	There is a 1-1 correspondence between universal SAS-o and IFP maps $\US^- \rightarrow \Yc$.
\end{corollary}

The state space in the proof of \cref{thrm_top_SAS_rep} is a function space endowed with the topology of point-wise convergence.
As such, it is normable only in the finite-dimensional case, as we noted in \cref{prop_univ_not_normable}.
Obtaining SAS on Banach spaces is possible by strengthening the stability of the SAS and the IFP of its output functional.

\begin{definition}
	We call a SAS $(\Xc,f)$ {\bfi uniformly stable} if it is stable, the map $f(\cdot,u) \colon \Xc \rightarrow \Xc$ is equicontinuous across $u \in \Uc$, and the difference $f(\cdot,\seq{u}{0}) \circ \dots \circ f(\cdot,\seq{u}{t+1})(H_f(\Seq{u}')) - H_f(\Seq{u})$ converges to zero as $t \rightarrow -\infty$ uniformly in $\Seq{u},\Seq{u}' \in \US^-$.
\end{definition}

We point out that the notion of uniform stability is an invariant under isomorphisms.

\begin{definition}
	A map $H \colon \US^- \rightarrow \Yc$ is said to have the {\bfi uniform input forgetting property (uIFP)} if the difference $H(\Seq{u}',\seq{u}{t+1},\dots,\seq{u}{0}) - H(\Seq{u})$ converges to zero as $t \rightarrow -\infty$ uniformly in $\Seq{u},\Seq{u}' \in \US^-$.
\end{definition}

\begin{proposition}
\label{prop_Banach_SAS_rep}
	A map $H \colon \US^- \rightarrow \Yc$ is bounded\,\footnote{%
If $\Yc$ is normable, then the notion of a bounded subset is standard.
If $\Yc$ is not normable, we recall that a subset $A \subseteq \Yc$ is bounded if for every open neighborhood $\Oc \subseteq \Yc$ of the origin there exists a scalar $\lambda$ such that $A \subseteq \lambda \Oc$.}\,%
and has the uIFP if and only if $H$ is the output functional of a uniformly stable SAS-o with bounded inhomogeneity.
Furthermore, if $\Yc$ is $\diamondsuit$, where $\diamondsuit \in \{$normable, complete, Fr{\'e}chet, Banach$\}$, then the state space of the SAS can be taken to be $\diamondsuit$.
\end{proposition}

\begin{proof}
	It follows from \cref{rem_stable_SAS_solutions} that the output functional of a uniformly stable SAS-o $(\Xc,f,h)$ has the uIFP.
Write $f(x,u) = A_u x + b_u$ with linear maps $A_u \colon \Xc \rightarrow \Xc$ and vectors $b_u \in \Xc$.
We show that $H_f$ is bounded if $B := \{ b_u \colon u \in \Uc \}$ is bounded.
Fix $\Seq{u}^* \in \US^-$, and denote $x_* := H_f(\Seq{u}^*)$.
Let $\Oc \subseteq \Xc$ be an open neighbourhood of the origin, and choose an absolutely convex open neighborhood $\Vc \subseteq \Xc$ of the origin with $\Vc + \Vc \subseteq \Oc$.
By uniform stability, there exists $t \in \Z_-$ such that $H_f(\US^-) \subseteq \Rc_t + \Vc$, where $\Rc_t := \{ f(\cdot,\seq{u}{0}) \circ \dots \circ f(\cdot,\seq{u}{t+1})(x_*) \colon \Seq{u} \in \US^- \}$.
The set $\Rc_t$ is bounded by equicontinuity of $f(\cdot,u)$ across $u \in \Uc$.
Choosing $\lambda \geq 1$ with $\Rc_t \subseteq \lambda \Vc$, we obtain $H_f(\US^-) \subseteq \lambda \Vc + \Vc \subseteq \lambda \Oc$, which shows that $H_f(\US^-)$ is bounded.

Conversely, suppose $H$ is bounded and has the uIFP.
Let $(\Xc_c,f,h)$ be the stable SAS-o with output functional $H$ that we constructed in the proof of \cref{thrm_top_SAS_rep}.
Denote by $\Xc_{c,b} \subseteq \Xc_c$ the subspace of all bounded functions that satisfy \cref{item_pf_prop_Banach_SAS_rep} below, endowed with the topology of uniform convergence.
This topology inherits $\diamondsuit$ from $\Yc$.
\begin{enumerate}
\FRitem{P3}\label{item_pf_prop_Banach_SAS_rep}
$x(\Seq{u},t)$ converges to zero as $t \rightarrow -\infty$ uniformly in $\Seq{u} \in \US^-$.
\end{enumerate}
The inhomogeneous part of $f$ belongs to $\Xc_{c,b}$ and is uniformly bounded by the uIFP and boundedness of $H$.
Then, it becomes clear that $\Xc_{c,b}$ is invariant under $f$.
Furthermore, $f(\cdot,u)$ is equicontinuous across $u \in \Uc$ with respect to the stronger topology of uniform convergence, and we obtain a SAS $(\Xc_{c,b},f)$.
Using \cref{item_pf_prop_Banach_SAS_rep} and the uIFP of $H$ in \eqref{eq_pf_thrm_top_SAS_rep_diff} verifies stability.
Plugging elements of the form $H_f(\Seq{u}')$ into $x$ in \eqref{eq_pf_thrm_top_SAS_rep_diff}, the uIFP of $H$ also yields uniform stability.
\end{proof}

\hide{%

Coming back to the discussion of finite-dimensional SAS, let us now extend the Hankel matrix framework \cite{Sontag1979}, \cite[Chapter 5]{Sontag1990} to maps with semi-infinite inputs and show that a finite Hankel matrix rank characterizes realizability by a finite-dimensional SAS-o.

\begin{definition}
	Having fixed some $\Seq{u}^* \in \US^-$, the {\bfi Hankel matrix }of a map $H \colon \US^- \rightarrow \Yc$ is the element $\Hb \in \Yc^{(\US^- \times \Z_-) \times (\US^- \times \Z_-)}$ given by
\begin{equation*}
	\Hb_{(\Seq{u},t),(\Seq{u}',s)}
	=
	H(\Seq{u}^*,\seq{u}{s}',\dots,\seq{u}{0}',\seq{u}{t+1},\dots,\seq{u}{0}) - H(\Seq{u}^*,\seq{u}{s+1}',\dots,\seq{u}{0}',\seq{u}{t+1},\dots,\seq{u}{0}).
\end{equation*}
The {\bfi rank} of $\Hb$ is the (algebraic) dimension of the affine span of $\{ (\Seq{u},t) \mapsto \Hb_{(\Seq{u},t),(\Seq{u}',s)} \colon \Seq{u}' \in \US^-,\, s \in \Z_- \}$ as a subspace of the vector space of functions $\US^- \times \Z_- \rightarrow \Yc$.
\end{definition}

\begin{example}
\label{ex_Hankel_SAS}
	If $(\Xc,f,h)$ is a stable SAS-o and $x_* := H_f(\Seq{u}^*)$, then, denoting by $A_u(x) := f(x,u) -f(0,u)$ the linear part of $f$, the Hankel matrix of the output functional is given by
\begin{equation*}
	\Hb_{(\Seq{u},t),(\Seq{u}',s)}
	= h \circ A_{\seq{u}{0}} \circ \dots \circ A_{\seq{u}{t+1}} \circ A_{\seq{u}{0}'} \circ \dots \circ A_{\seq{u}{s+1}'}(f(x_*,\seq{u}{s}') - x_*) - h(0).
\end{equation*}
\end{example}

\begin{proposition}
\label{prop_findim_SAS_rep}
	A map $H \colon \US^- \rightarrow \Yc$ has the IFP and a Hankel matrix of finite rank if and only if it is the output functional of a finite-dimensional stable SAS-o.
\end{proposition}

\begin{proof}
	Suppose $(\Xc,f,h)$ is a finite-dimensional stable SAS-o with output functional $H$.
We know from \cref{thrm_top_SAS_rep} that $H$ has the IFP.
Denote by $A_u(x) := f(x,u) - f(0,u)$ the linear part of $f$, and consider the affine map $\iota \colon \Xc \rightarrow \{\US^- \times \Z_- \rightarrow \Yc\}$, $x \mapsto \iota_x$ given by $\iota_x := (\Seq{u},t) \mapsto h \circ A_{\seq{u}{0}} \circ \dots \circ A_{\seq{u}{t+1}}(x) - h(0)$.
We know from \cref{ex_Hankel_SAS} that for every $\Seq{u}' \in \US^-$ and $s \in \Z_-$ there exists some $x \in \Xc$ such that $\Hb_{\cdot,(\Seq{u}',s)} = \iota_x$.
In other words, $\{ (\Seq{u},t) \mapsto \Hb_{(\Seq{u},t),(\Seq{u}',s)} \colon \Seq{u}' \in \US^-,\, s \in \Z_- \}$ is a subset of $\iota(\Xc)$, which is finite-dimensional by assumption.
Thus, the Hankel matrix has finite rank.

Conversely, suppose $H$ has the IFP and its Hankel matrix $\Hb$ has finite rank.
Let $(\Xc_c,f,h)$ be the stable SAS-o constructed in the proof of \cref{thrm_top_SAS_rep}, and  abbreviate $f_{s,\Seq{u}'} := f(\cdot,\seq{u}{0}') \circ \dots \circ f(\cdot,\seq{u}{s+1}')$.
Recall from the construction that $f_{s,\Seq{u}'}(0)$ is a map $\US^- \times \Z_- \rightarrow \Yc$.
We claim that $f_{s,\Seq{u}'}(0) = (\Seq{u},t) \mapsto \sum_{r=s+1}^0 \Hb_{(\Seq{u},t),(\Seq{u}',r)}$, which we show by induction over $s \in \Z_-$.
The induction start $s=0$ is trivial.
For the induction step, suppose the claim holds for $s \in \Z_-$.
By definition of $f$ and with the notation $\AUXstar{\Seq{u}'}{t}{\Seq{u}}$ from the proof of \cref{thrm_top_SAS_rep}, we have, denoting by $\Seq{u}'' := (\ldots,\seq{u}{-2}',\seq{u}{-1}')$ the shift of $\Seq{u}'$,                                                                                                                                                                                                                                   
\begin{equation*}
	f_{s-1,\Seq{u}'}(0)(\Seq{u},t)
	= f_{s,\Seq{u}''}(0)( \AUXstar{(\Seq{u}^*,\seq{u}{0}')}{t}{\Seq{u}} , t-1 ) + b_{\seq{u}{0}'}(\Seq{u},t)
	= \sum_{r=s+1}^0 \Hb_{( \AUXstar{(\Seq{u}^*,\seq{u}{0}')}{t}{\Seq{u}} , t-1 ) , ( \Seq{u}'' , r )} + \Hb_{(\Seq{u},t),(\Seq{u}',0)}.
\end{equation*}
We conclude the induction with the observation $\Hb_{( \AUXstar{(\Seq{u}^*,\seq{u}{0}')}{t}{\Seq{u}} , t-1 ) , ( \Seq{u}'' , r )} = \Hb_{(\Seq{u},t),(\Seq{u}',r-1)}$.
By the claim, the affine span of $\{f_{s,\Seq{u}'}(0) \colon \Seq{u}' \in \US^-,\, s \in \Z_-\}$, which is clearly invariant and which we denote by $\Xc'$, is contained in the linear span of $\{ (\Seq{u},t) \mapsto \Hb_{(\Seq{u},t),(\Seq{u}',s)} \colon \Seq{u}' \in \US^-,\, s \in \Z_- \}$.
Since the Hankel matrix has finite rank, it follows that $\Xc'$ is closed.
Thus, the restriction $(\Xc',f,h)$ is a finite-dimensional stable SAS-o with output functional $H$.
\end{proof}

}

\section{Realization theory for regular SAS}

\cref{prop_Banach_SAS_rep} gave rise to realizations of uIFP maps by SAS-o on Banach spaces.
However, the state map of those SAS-o was not necessarily contractive.
Output functionals of regular SAS-o are linked to maps that have an exponential version of the uIFP, as we show next.
In particular, the proof of \cref{thrm_reg_SAS_rep} below includes a proof of \cref{thrm_envelope_existence}.

\begin{assumption}
\label{assmpt_target_Banach}
	In this section, we assume that the locally convex space $\Yc$ that we fixed throughout is a Banach space $(\Yc,\norm{\cdot}_{\Yc})$.
\end{assumption}

\begin{definition}
	A map $H \colon \US^- \rightarrow \Yc$ is said to have the {\bfi exponential uniform input forgetting property (exp-uIFP)} if there exists a constant $\beta \in (0,1)$ such that
\begin{equation*}
	\sup_{\Seq{u},\Seq{u}' \in \US^-} \, \sup_{t \in \Z_-} \, \beta^t \norm{ H(\Seq{u}',\seq{u}{t+1},\dots,\seq{u}{0}) - H(\Seq{u}) }_{\Yc}
	< \infty.
\end{equation*}
\end{definition}

\begin{theorem}
\label{thrm_reg_SAS_rep}
	A map $H \colon \US^- \rightarrow \Yc$ has the exp-uIFP if and only if it is the output functional of a regular SAS-o if and only if it is the output functional of a regular envelope.
\end{theorem}

\begin{proof}
	By \cref{lem_envelope_sub_functional}, if $H$ is the output functional of a regular envelope, then it is also the output functional of a regular SAS-o.
It follows from \cref{rem_stable_SAS_solutions, rem_reg_SAS} that the output functional of a regular SAS-o has the exp-uIFP.
Conversely, suppose $H$ has the exp-uIFP with constant $\beta \in (0,1)$.
Let $(\Xc_c,f,h)$ be the stable SAS-o with output functional $H$ constructed in the proof of \cref{thrm_top_SAS_rep}.
Fix $\gamma \in [\beta,1)$, and consider the subspace $\Xc_{\gamma} := \{x \in \Xc_c \colon \norm{x}_{\gamma} < \infty\}$ with norm $\norm{x}_{\gamma} := \sup_{\Seq{u} \in \US^-} \sup_{t \in \Z_-} \gamma^t \norm{x(\Seq{u},t)}_{\Yc}$.
Since $(\Yc,\norm{\cdot}_{\Yc})$ is Banach, so is $(\Xc_{\gamma},\norm{\cdot}_{\gamma})$.
The exp-uIFP of $H$ guarantees that the inhomogeneous part of $f$ belongs to $\Xc_{\gamma}$.
By definition of the linear part of the state map $f$, we have
\begin{equation*}
	\norm{f(x,u)-f(x',u)}_{\gamma}
	\leq \sup_{\Seq{u} \in \US^-} \sup_{t \in \Z_-} \gamma^{t-1} \gamma \norm{x(\Seq{u},t-1)-x'(\Seq{u},t-1)}_{\Yc}
	\leq \gamma \norm{x-x'}_{\gamma}.
\end{equation*}
Thus, $f(\Xc_{\gamma} \times \Uc) \subseteq \Xc_{\gamma}$, and the restriction $(\Xc_{\gamma},f,h)$ is a regular SAS-o with output functional $H$.
Now, take any monotone sequence $(\gamma_n)_{n \in \N} \subseteq [\beta,1)$ with $\lim_{n \rightarrow \infty} \gamma_n = 1$, and let $\Xc_n \subseteq \Xc_{\gamma_n}$ be the closure of the affine span of $H_f(\US^-)$ with respect to the norm $\norm{\cdot}_{\gamma_n}$.
Then, each $(\Xc_n,f)$ is span-reachable by \cref{lem_span_reach}.
Let $\Xc := \bigcup_{n \in \N} \Xc_n$, endowed with the finest locally convex topology for which each inclusion $\Xc_n \hookrightarrow \Xc$ is continuous.
This topology is Hausdorff since it is, by definition, at least as fine as the topology of point-wise convergence.
With respect to this topology, the restriction $f(\cdot,u) \colon \Xc \rightarrow \Xc$ remains continuous for each $u \in \Uc$ by \cref{rem_envelope_inductive_limit}, as does the restriction $h \colon \Xc \rightarrow \Yc$.
Thus, $(\Xc,f,h)$ is a SAS-o.
We claim that $(\Xc,f,h)$ is a regular envelope.
To see that it is stable, let $\Seq{u} \in \US^-$, $x \in \Xc$, and let $\Oc \subseteq \Xc$ be an open neighborhood of $H_f(\Seq{u})$.
Take $m \in \N$ so that $x \in \Xc_m$.
Since $\Oc \cap \Xc_m$ is an open neighborhood of $H_f(\Seq{u})$ in $\Xc_m$, stability of $(\Xc_m,f,h)$ yields some $t_0 \in \Z_-$ such that $f_{t,\Seq{u}}(x) \in \Oc \cap \Xc_m$ for all $t \leq t_0$, which concludes stability of $(\Xc,f,h)$.
It remains to be shown that for any span-reachable regular SAS-o $(\Xc',f',h')$ with output functional $H$ there exist an $n \in \N$ and a morphism from $(\Xc',f',h')$ to $(\Xc_n,f,h)$.
Since $(\Xc_c,f,h)$ restricted to a subspace is universal, there exists a morphism $\rho$ from $(\Xc',f',h')$ to $(\Xc_c,f,h)$, and it admits the explicit formula \eqref{eq_pf_thrm_top_SAS_rep_morphism}.
Take $n \in \N$ large enough so that $\gamma_n$ is greater than or equal to the contraction rate of the SAS $(\Xc',f')$.
If $L \geq 0$ denotes the Lipschitz constant of $h'$, then the contractivity of $(\Xc',f')$ in formula \eqref{eq_pf_thrm_top_SAS_rep_morphism} shows that $\norm{ \rho(x) - \rho(x') }_{\gamma_n} \leq L \norm{x-x'}_{\Xc'}$ for any $x,x' \in \Xc'$.
Since we know that $\rho \circ H_{f'} = H_f$, this shows that $\rho(\Xc') \subseteq \Xc_{\gamma_n}$ and that $\rho$ is continuous as a map $\Xc' \rightarrow \Xc_{\gamma_n}$.
By span-reachability, we have $\rho(\Xc') \subseteq \Xc_n$, as desired.
\end{proof}

With the uniqueness up to unique isomorphisms of regular envelopes from \cref{prop_envelope_SAS_unique}, we obtain an analogue of \cref{cor_IFP_univ_SAS}.

\begin{corollary}
	There is a 1-1 correspondence between regular envelopes and exp-uIFP maps $\US^- \rightarrow \Yc$.
\end{corollary}

%\begin{example}
%	A map $H \colon \US^- \rightarrow \Yc$ can be realized as the output functional of a regular SAS-o if and only if there exist constants $C \in \R$ and $\beta \in (0,1)$ and there exist maps $H_{-k} \colon \Uc^{k+1} \rightarrow \Yc$, $k \in \N_0$, uniformly bounded by $C\beta^k$ such that $H(\Seq{u}) = \sum_{s \in \Z_-} H_s(\seq{u}{s},\dots,\seq{u}{0})$ for all $\Seq{u} \in \US^-$.
%Indeed, one direction is an application of \cref{thrm_reg_SAS_rep} since the series representation guarantees the exp-uIFP, and the other direction follows from the formula in \eqref{eq_rem_SAS_formula}.
%\end{example}

\begin{example}
\label{ex_contraction}
	Suppose $(\Mc,d_{\Mc})$ is a complete metric space, $F \colon \Mc \times \Uc \rightarrow \Mc$ is uniformly contractive in its first argument with rate $\beta \in (0,1)$, and $g \colon \Mc \rightarrow \Yc$ is Lipschitz continuous with Lipschitz constant $L \geq 0$.
Suppose further that there exists a non-empty, bounded, closed subset $\Bc \subseteq \Mc$ such that $F(\Bc \times \Uc) \subseteq \Bc$.
Then, for every input sequence $\Seq{u} \in \US^-$ there is a unique solution $\Seq{x} \in \Bc^{\Z_-}$ to the state equation $\seq{x}{t} = F(\seq{x}{t-1},\seq{u}{t})$ in $\Bc$, which induces a functional $H_F \colon \US^- \rightarrow \Mc$, $\Seq{u} \mapsto \seq{x}{0}$ (this is a straightforward application of the Banach fixed point theorem as done in \cite{RC7, RC9}).
The map $H := g \circ H_F \colon \US^- \rightarrow \Yc$ has the exp-uIFP.
Indeed, an inductive argument with the contractivity readily yields
\begin{equation}
\label{eq_ex_contraction}
	\beta^t \norm{ H(\Seq{u}',\seq{u}{t+1},\dots,\seq{u}{0}) - H(\Seq{u}'',\seq{u}{t+1},\dots,\seq{u}{0}) }_{\Yc}
	\leq L d_{\Mc}(H_F(\Seq{u}'),H_F(\Seq{u}''))
	\leq L \, \mathrm{diameter}(\Bc).
\end{equation}
By \cref{thrm_reg_SAS_rep}, $H$ can be realized as the output functional of a regular SAS-o.
\end{example}

Lastly, we take note of a concrete example that is prevalent in the literature on machine learning of dynamics and time series.
This example is purely illustrative, we do not suggest real-world adoption of infinite-dimensional SAS-o in place of recurrent neural networks.

\begin{example}
\label{ex_ESN}
	We examine a special case of \cref{ex_contraction}.
Let $A \in \R^{n \times n}$ be a matrix with spectral radius strictly smaller than 1, and let $C \in \R^{n \times d}$ and $\zeta \in \R^n$.
Let $\sigma \colon \R^n \rightarrow [-1,1]^n$ be 1-Lipschitz continuous, and consider the \textit{Echo State Network} $F(x,u) = \sigma( Ax+Cu+\zeta )$ with a Lipschitz continuous output transformation $g \colon \R^n \rightarrow \R^o$.
Then, there exists a regular SAS-o with output functional $g \circ H_F$ (and whose state map is jointly continuous; see \cref{ex_app_contraction} in \cref{app_cont_SAS}).
\end{example}

\section{Conclusion}

We have developed a realization theory for state-affine systems that process semi-infinite input sequences and whose state spaces are allowed to be infinite-dimensional locally convex spaces.
This semi-infinite input setting is natural in reservoir computing and in signal processing, and it forces systems responses to adhere to an input forgetting property.
We identified this input forgetting property as well as a uniform and an exponential version as the exact conditions for a functional to be realizable by a stable, uniformly stable, or regular systems.
On the state-space side, we constructed canonical representatives in the form of universal systems and, in the regular case, of regular envelopes given by inductive limits of Banach state-affine systems, and we proved that both are uniquely determined by their output functional up to unique isomorphisms.
In finite dimensions, these notions collapse onto classical span-canonicality, while in infinite dimensions they are strictly stronger and complementary to competing notions of minimality from the existing literature.
The theory presented here provides a common realization-theoretical background against which the universal approximation, random projection, and quantum appearances of state-affine systems in reservoir computing can all be viewed.

A byproduct of \cref{thrm_reg_SAS_rep} that we expect to be of independent interest for the reservoir computing community is that echo state networks in the contractive regime admit exact realizations by regular SAS.
The nonlinearity of the activation function can be traded for an infinite-dimensional state space on which the dynamics are affine in the state, so that SAS are not merely universal approximators in the reservoir computing sense but exact representations of these architectures.
A natural companion project is to turn the universal system and regular envelope constructions of this paper into implementable canonicalization and model reduction algorithms, extending to the state-affine setting the program initiated for recurrent networks in \cite{RC16}.
Natural extensions of our results include stochastic input signals and the transfer of the reservoir computing viewpoint adopted here to the linear parameter-varying and linear switched system classes whose finite-dimensional stability and minimality properties were studied in \cite{PetreczkyORD2026}, as well as to the quantum reservoir computing setting of \cite{QRC1}.

\acks{%
The authors acknowledge partial financial support and the hospitality of the HUN-REN Institute for Computer Science and Control (SZTAKI).
JPO and FR acknowledge partial financial support from the School of Physical and Mathematical Sciences of the Nanyang Technological University.
The authors thank Lyudmila Grigoryeva for helpful comments and discussions.}

\AIdec{%
The authors used Claude (Anthropic) during the preparation of this manuscript to assist with refining the writing and improving the exposition.
The content of the discussions, the bibliographic material, and the mathematical results and their proofs have been prepared by the authors.
The authors take full responsibility for the scientific content, originality, and conclusions of the manuscript.}

\appendix

\section{Inductive topologies}
\label{app_inductive}

Suppose $\Vc$ is a vector space and $\Vc_1 \subseteq \Vc_2 \subseteq \ldots$ are nested subspaces of $\Vc$ such that $\Vc = \bigcup_{n \in \N} \Vc_n$.
Suppose each $\Vc_n$ carries a topology that makes it a locally convex space and such that the inclusions $\Vc_n \hookrightarrow \Vc_{n+1}$ are continuous.
The \textit{inductive topology} on $\Vc$ is the finest locally convex topology such that each inclusion $\Vc_n \hookrightarrow \Vc$ is continuous.
The inductive topology always exists but is not necessarily Hausdorff.
If it happens to be Hausdorff, then $\Vc$ agrees with the \textit{inductive limit} of $(\Vc_n)_{n \in \N}$, whose definition we do not recall here.
If each $\Vc_n$ is closed in $\Vc_{n+1}$, then the inductive limit is called \textit{strict} \cite[Chapter II.6]{Schaefer1999}.

The definition of a regular envelope $(\Xc,f,h)$ requires $\Xc$ to carry the inductive topology.
At the same time, the definition of a SAS-o itself requires $\Xc$ to be Hausdorff.
Thus, the state space $\Xc$ of a regular envelope is the inductive limit of its nested invariant subspaces $(\Xc_n)_{n \in \N}$, which clarifies \cref{rem_envelope_inductive_limit}.
We point out that this inductive limit is eventually strict if and only if $(\Xc,f,h)$ is regular.
Indeed, if $\Xc_n$ is closed in $\Xc_{n+1}$ for all $n \geq m$, then $\Xc_m = \Xc_{m+1} = \ldots$ by span-reachability, which forces $\Xc = \Xc_m$.
On the other hand, if $(\Xc,f,h)$ is regular, then there exist an $n \in \N$ and a morphism $\rho \colon \Xc \rightarrow \Xc_n$ from $(\Xc,f,h)$ to $(\Xc_n,f,h)$.
By uniqueness of morphisms on span-reachable SAS-o, $\rho$ must be both a left- and a right-inverse of the inclusion $\Xc_n \hookrightarrow \Xc$, which implies that $\Xc_m = \Xc_n$ for all $m \geq n$.
Thus, unless a regular envelope happens to be regular itself, this is a non-strict inductive limit construction.

\section{Finite-words construction}
\label{app_finite_words}

Instead of the state space $\Xc$ consisting of maps $\US^- \times \Z_- \rightarrow \Yc$ satisfying \cref{item_pf_thrm_top_SAS_rep_causal}, consider the state space $\Xc'$ of maps $\bigcup_{l \in \N_0} \Uc^l \rightarrow \Yc$.
The domain $\bigcup_{l \in \N_0} \Uc^l$ represents words of arbitrary finite length with alphabet $\Uc$ and is the one used by Sontag in \cite{Sontag1979} and subsequent works.
There is a natural bijection $\Xc \rightarrow \Xc'$ between these two state spaces that sends an element $x \in \Xc$ to the map $w \mapsto x((\Seq{u}^*,w), -l(w))$, where $\Seq{u}^* \in \US^-$ is any fixed element and $l(w)$ denotes the length of the word $w \in \Uc^{l(w)}$.
Under this bijection, the SAS-o constructed in our work can also be obtained by taking suitable closures of the state space of the SAS-o in \cite{Sontag1979} (up to a shift), and one can naturally translate the Hankel matrix rank framework \cite{Sontag1979} to characterise output functionals of finite-dimensional SAS.
The space of functionals $\US^- \rightarrow \Yc$ with the IFP maps injectively but not surjectively into the space of functionals $\bigcup_{l \in \N_0} \Uc^l \rightarrow \Yc$.
The functionals $\bigcup_{l \in \N_0} \Uc^l \rightarrow \Yc$ outside the range of this injection are precisely those that are realizable in Sontag's algebraic framework but fail to be realizable as the output functional of our stable SAS-o.

\section{Categorical description}
\label{app_category}

Let $\Sc$ denote the category whose objects are span-reachable stable SAS-o and whose morphisms are morphisms in the sense of \cref{def_morphism}.
Let $\Hc$ denote the category whose objects are maps $\US^- \rightarrow \Yc$ that have the IFP and whose only morphisms are the identities between the same objects.
Let $F \colon \Sc \rightarrow \Hc$ denote the functor that assigns a SAS-o its output functional.
This functor is well-defined since any two stable SAS-o between which there exists a morphism must have the same output functional, as noted in \cref{rem_morphism}.\cref{item_rem_morphism_uniqueness}.
Then, universal SAS-o satisfy the following universal property.
Given any object $H \in \Hc$, the universal SAS-o $S \in \Sc$ with output functional $H$, which exists by \cref{thrm_top_SAS_rep}, is the unique (up to unique isomorphisms) object in $\Sc$ such that for any object $S' \in \Sc$ with $F(S') = F(S) = H$ there exists a unique morphism from $S'$ to $S$.
Equivalently, the universal SAS-o with output functional $H$ is the terminal object of the fibre $F^{-1}(H)$.
A regular envelope, by contrast, is the least upper bound of $F^{-1}(H) \cap \Rc$ in $\Sc$, where $\Rc \subseteq \Sc$ denotes the subcategory of span-reachable regular SAS-o.
However, since a regular envelope might not belong to $\Rc$, this least upper bound need not be a terminal object of $F|_{\Rc}^{-1}(H)$.

This category-theoretical interpretation links our work to that of Ehrig and Kreowski on automata \cite{EhrigKreowski1976} and that of Arbib and Manes \cite{ArbibManes1980}.
These works obtain `minimal' realizations of systems driven by finite input words, as in \cref{app_finite_words}, by reduction and by image factorization, respectively.
Contrary to ours, their constructions permit unstable realizations and therefore do not warrant a discussion of input forgetting properties.
In our setting, the minimal systems of \cite{EhrigKreowski1976} are those terminal objects of fibres all of whose incoming morphisms are reductions (surjective), and minimal systems are terminal but not conversely.
The morphisms received by a universal SAS-o have dense range by \cref{lem_span_reach}.\cref{item_lem_span_reach_morph} but need not be surjective (see \cref{ex_lp}).
Similarly, a regular envelope receives a unique morphism with dense range from every span-reachable regular SAS-o with the same output functional by \cref{lem_span_reach, lem_envelope_span_reach} but in general not a surjective one.
We remark that the notion of observability in \cite{ArbibManes1980} (for the factorization system closest to our setting) is the topological observability discussed in \cref{app_top_obs}.

\section{Topological Observability}
\label{app_top_obs}

Yamamoto \cite{Yamamoto1981, Yamamoto1982} develops a realization theory for continuous-time linear systems with complete state spaces.
He uses a continuous-time analogue of finite-words inputs by taking a strict inductive limit of $L^2[T,0]$ as $T \rightarrow -\infty$ as input space, which permits realizations that are unstable in our sense and creates topological subtleties on the input domain that are invisible in the discrete-time setup.
His remedy to the phenomenon observed in our \cref{ex_lp} is to strengthen observability to \textit{topological observability}, which requires that states depend continuously on their observed outputs.
In effect, topological observability (translated to our discrete-time setup) is equivalent to the morphism in \eqref{eq_pf_thrm_top_SAS_rep_morphism} being an embedding, where different choices for the topology on the co-domain of the morphism lead to different notions of topological observability.
In this context, the morphism in \eqref{eq_pf_thrm_top_SAS_rep_morphism} (up to constant shift) is also known as the \textit{observability map}.
If using the product topology on the co-domain, then a stable SAS-o on a complete state space is span-reachable and topologically observable if and only if it is universal in our sense.
This topological observability breaks down on infinite-dimensional \textit{Banach} state spaces if $\Yc$ is finite dimensional, which follows from \cref{prop_univ_not_normable} and connects to insights from \cite[Section 7]{Yamamoto1982}.
However, note that Yamamoto works with complete state spaces by default whereas a universal SAS-o may fail this condition.
If using the topology of uniform convergence, then the SAS-o exhibited in \cref{prop_Banach_SAS_rep} trivially becomes topologically observable;
and if using the topology induced by the norm $\norm{\cdot}_{\gamma}$ from the proof of \cref{thrm_reg_SAS_rep}, then a span-reachable topologically observable SAS-o becomes isomorphic to one of the levels in a regular envelope.
A regular envelope itself is topologically observable if and only if it is regular by the argument in \cref{app_inductive} about eventual strictness of the inductive limit.

Span-reachability and observability can also be achieved by quotient reduction, and topological observability determines whether this reduction yields a universal SAS-o.
Given a stable SAS-o $(\Xc,f,h)$, its restriction to the closure $\Xc_0$ of the affine span of $H_f(\US^-)$ is a span-reachable stable SAS-o with the same output functional.
Let $\rho$ be the morphism given by \eqref{eq_pf_thrm_top_SAS_rep_morphism} for this restriction.
Since $\rho$ is continuous and affine, the set $\Nc := \{ x - x' \colon x,x' \in \Xc_0,\, \rho(x) = \rho(x') \}$ of unobservable directions is a closed linear subspace that is invariant under the linear parts of the maps $f(\cdot,u)$, so $f$ and $h$ descend to the locally convex quotient $\Xc_0/\Nc$, and the canonical projection is a surjective morphism.
By \cref{rem_morphism} and \cref{lem_span_reach}, the reduced SAS-o is span-reachable and stable and has the same output functional; it is observable by construction of $\Nc$, and regular with respect to the quotient norm if $(\Xc,f)$ is regular.
Moreover, $\rho$ factors through an injective morphism $\bar{\rho}$ with dense range from the reduced SAS-o to the universal SAS-o from the proof of \cref{thrm_top_SAS_rep}.
If $\Xc$ is finite-dimensional, then the reduced SAS-o is universal by \cref{prop_canonical}, so the state space of a universal SAS-o is the quotient of $\Xc_0$ by the unobservable directions, as in the classical theory.
In general, the reduced SAS-o is universal if and only if it is topologically observable and $\bar{\rho}$ has closed range, by \cref{prop_univ_SAS_unique}.

\section{Jointly continuous SAS}
\label{app_cont_SAS}

Throughout \cref{app_cont_SAS}, adopt \cref{assmpt_target_Banach}, and suppose now $\Uc$ is a Hausdorff topological space so that we can speak of joint continuity of the state map of a SAS.

\begin{proposition}
\label{prop_cont_SAS_rep}
	A bounded map $H \colon \US^- \rightarrow \Yc$ has the uIFP and property \cref{item_prop_cont_SAS_rep} below if and only if it is the output functional of a uniformly stable SAS-o whose state map is jointly continuous.
\begin{enumerate}
\FRitem{C1}\label{item_prop_cont_SAS_rep}
The difference $H(\Seq{u}',u,\seq{u}{t+1},\dots,\seq{u}{0}) - H(\Seq{u}',u',\seq{u}{t+1},\dots,\seq{u}{0})$ converges to zero as $u' \rightarrow u$ uniformly in $(\Seq{u},t) \in \US^- \times \Z_-$ for every $u \in \Uc$ and $\Seq{u}' \in \US^-$.
\end{enumerate}
\end{proposition}

\begin{proof}
	Suppose $(\Xc,f,h)$ is a uniformly stable SAS-o with output functional $H$ and $f$ being jointly continuous.
We know from \cref{prop_Banach_SAS_rep} that $H$ has the uIFP.
As usual, abbreviate $f_{t,\Seq{u}} := f(\cdot,\seq{u}{0}) \circ \dots \circ f(\cdot,\seq{u}{t+1})$ so that $H(\Seq{u}',u,\seq{u}{t+1},\dots,\seq{u}{0}) = h \circ f_{t,\Seq{u}} \circ f(H_f(\Seq{u}'),u)$ by \cref{rem_stable_SAS_solutions}.
Let $u \in \Uc$, $\Seq{u}' \in \US^-$, and let $\Oc \subseteq \Yc$ be an open neighborhood of the origin.
By uniform stability, there exists some $t_0 \in \Z_-$ such that the difference $\delta := h \circ f_{t,\Seq{u}} \circ f(H_f(\Seq{u}'),u) - h \circ f_{t,\Seq{u}} \circ f(H_f(\Seq{u}'),u')$ belongs to $\Oc$ for every $u' \in \Uc$, $\Seq{u} \in \US^-$, and $t < t_0$.
For any fixed $t \in \{t_0,\dots,0\}$, joint continuity and equicontinuity of $f$ readily yield an open neighborhood $U_t \subseteq \Uc$ of $u$ such that $\delta \in \Oc$ for every $u' \in U_t$ and $\Seq{u} \in \US^-$.
Since this concerned only finitely many $t$, we can intersect to a common open neighborhood $U_0 \cap \dots \cap U_{t_0}$ of $u$.

Conversely, suppose $H$ has the uIFP and property \cref{item_prop_cont_SAS_rep}.
Let $(\Xc_{c,b},f,h)$ be the uniformly stable SAS-o from the proof of \cref{prop_Banach_SAS_rep}, whose state space is Banach by \cref{assmpt_target_Banach}.
A possible norm on $\Xc_{c,b}$ is the supremum-norm $\norm{\cdot}_{\infty}$, with respect to which the map $f(\cdot,u) \colon \Xc_{c,b} \rightarrow \Xc_{c,b}$ is clearly 1-Lipschitz continuous for every fixed $u \in \Uc$.
By definition of $f$ and the explicit formula for $H_f$, we know that
\begin{equation*}
	\norm{ f(H_f(\Seq{u}'),u) - f(H_f(\Seq{u}'),u') }_{\infty}
	= \sup_{\Seq{u} \in \US^-} \sup_{t \in \Z_-} \norm{ H(\Seq{u}',u,\seq{u}{t+1},\dots,\seq{u}{0}) - H(\Seq{u}',u',\seq{u}{t+1},\dots,\seq{u}{0}) }_{\Yc}.
\end{equation*}
Thus, property \cref{item_prop_cont_SAS_rep} is exactly continuity of the map $f(x,\cdot) \colon \Uc \rightarrow \Xc_{c,b}$ for every fixed $x \in H_f(\US^-)$.
Since $f$ is affine and 1-Lipschitz in the state variable, it follows that $f$ is jointly continuous on $\Xc \times \Uc$, where $\Xc \subseteq \Xc_{c,b}$ denotes the closure of the affine span of $H_f(\US^-)$.
In particular, the restriction $(\Xc,f,h)$ is the SAS-o we were looking for.
\end{proof}

\begin{proposition}
\label{prop_cont_reg_SAS_rep}
	A map $H \colon \US^- \rightarrow \Yc$ has the exp-uIFP and property \cref{item_prop_cont_reg_SAS_rep} below if and only if it is the output functional of a regular SAS-o whose state map is jointly continuous.
\begin{enumerate}
\FRitem{C2}\label{item_prop_cont_reg_SAS_rep}
There exists a constant $\beta \in (0,1)$ such that for all $u \in \Uc$, $\Seq{u}' \in \US^-$, and $\epsilon > 0$ there exists an open neighborhood $U \subseteq \Uc$ of $u$ such that for all $u' \in U$, $\Seq{u} \in \US^-$, and $t \in \Z_-$
\begin{equation*}
	\beta^t \norm{ H(\Seq{u}',u,\seq{u}{t+1},\dots,\seq{u}{0}) - H(\Seq{u}',u',\seq{u}{t+1},\dots,\seq{u}{0}) }_{\Yc}
	\leq \epsilon.
\end{equation*}
\end{enumerate}
\end{proposition}

\begin{proof}
	Suppose $(\Xc,f,h)$ is a regular SAS-o with output functional $H$.
We know from \cref{thrm_reg_SAS_rep} that $H$ has the exp-uIFP.
As above, abbreviate $f_{t,\Seq{u}} := f(\cdot,\seq{u}{0}) \circ \dots \circ f(\cdot,\seq{u}{t+1})$.
By \cref{rem_stable_SAS_solutions} and contractivity, with $L \geq 0$ denoting the Lipschitz constant of $h$,
\begin{equation*}
	\beta^t \norm{ H(\Seq{u}',u,\seq{u}{t+1},\dots,\seq{u}{0}) - H(\Seq{u}',u',\seq{u}{t+1},\dots,\seq{u}{0}) }_{\Yc}
	\leq L \norm{ f(H_f(\Seq{u}'),u) - f(H_f(\Seq{u}'),u') }_{\Yc}.
\end{equation*}
Based on this, joint continuity of $f$ implies property \cref{item_prop_cont_reg_SAS_rep}.

Conversely, suppose $H$ has the exp-uIFP and property \cref{item_prop_cont_reg_SAS_rep}.
Since the inequalities in the exp-uIFP and in property \cref{item_prop_cont_reg_SAS_rep} continue to hold after increasing the constant $\beta \in (0,1)$ used therein, we may assume that both properties use the same $\beta$.
Let $(\Xc_{\beta},f,h)$ be the SAS-o constructed in the first step in the proof of \cref{thrm_reg_SAS_rep} (with $\gamma=\beta$).
By definition of the norm on $\Xc_{\beta}$,
\begin{equation*}
	\norm{f(H_f(\Seq{u}'),u) - f(H_f(\Seq{u}'),u')}_{\beta}
	= \sup_{\Seq{u} \in \US^-} \sup_{t \in \Z_-} \beta^t \norm{ H(\Seq{u}',u,\seq{u}{t+1},\dots,\seq{u}{0}) - H(\Seq{u}',u',\seq{u}{t+1},\dots,\seq{u}{0}) }_{\Yc}.
\end{equation*}
Thus, we get from property \cref{item_prop_cont_reg_SAS_rep} that $f(x,\cdot) \colon \Uc \rightarrow \Yc$ is continuous for every fixed $x \in H_f(\US^-)$.
We conclude exactly as at the end of the proof of \cref{prop_cont_SAS_rep}.
\end{proof}

\begin{example}
\label{ex_app_contraction}
	Let us revisit \cref{ex_contraction}.
Denoting $p := H_f(\Seq{u})$, inequality \eqref{eq_ex_contraction} shows that
\begin{equation*}
\begin{split}
	\beta^t \norm{ H(\Seq{u}',u,\seq{u}{t+1},\dots,\seq{u}{0}) - H(\Seq{u}'',u',\seq{u}{t+1},\dots,\seq{u}{0}) }_{\Yc}
	&\leq L d_{\Mc}( H_F(\Seq{u}',u) , H_F(\Seq{u}',u') )
	\\
	&= L d_{\Mc}( F(p,u) , F(p,u') ).
\end{split}
\end{equation*}
Thus, if the map $F(p,\cdot) \colon \Uc \rightarrow \Mc$ is continuous for all $p \in \Mc$, then $H$ can be realized as the output functional of a regular SAS-o whose state map is jointly continuous.
\end{example}

Under minor assumptions, regularity of a SAS is implicit in the finite-dimensional case.
The following result has appeared in a similar form in \cite[Proposition 3]{QRC1}.

\begin{proposition}
\label{prop_findim_regular}
	Suppose $\Uc$ is compact and $\US^- = \Uc^{\Z_-}$.
Any finite-dimensional stable SAS whose state map is jointly continuous is regular.
\end{proposition}

\begin{proof}
	Let $(\Xc,f)$ be a finite-dimensional stable SAS.
Then, $\Ac := \{ x \mapsto f(x,u) - f(0,u) \colon u \in \Uc \}$ is a set of matrices.
By compactness of $\Uc$, if $f$ is jointly continuous, then $f(\{0\} \times \Uc)$ is bounded and $\Ac$ is compact (in the unique locally convex topology).
Since $\US^- = \Uc^{\Z_-}$, stability of $(\Xc,f)$ implies that any infinite matrix product taken from $\Ac$ converges to zero.
Since $\Ac$ is compact, this convergence property is known to hold if and only if there exist a norm $\norm{\cdot}_{\Xc}$ on $\Xc$ and a constant $\beta \in (0,1)$ such that $\norm{A(x)}_{\Xc} \leq \beta \norm{x}_{\Xc}$ for all $x \in \Xc$ and $A \in \Ac$; see \cite[Corollary 6.4]{Hartfiel2001}.
Completeness of the norm is implicit in finite dimensions.
Thus, $(\Xc,f)$ is regular.
Let us remark that although \cite[Corollary 6.4]{Hartfiel2001} a priori only asserts the existence of a matrix norm, its proof reveals that this matrix norm is, in fact, the operator norm induced by a vector norm; see also \cite[Theorem 2.19]{Hartfiel2001}.
\end{proof}

\hide{%

\begin{corollary}
	Suppose $\Uc$ is compact and $\US^- = \Uc^{\Z_-}$.
A map $H \colon \US^- \rightarrow \Yc$ has the exp-uIFP, property \cref{item_prop_cont_reg_SAS_rep}, and a Hankel matrix of finite rank if and only if it is the output functional of a finite-dimensional stable SAS-o whose state map is jointly continuous.
\end{corollary}

\begin{proof}
	If $H$ is the output functional of a finite-dimensional stable SAS-o whose state map is jointly continuous, then the exp-uIFP and property \cref{item_prop_cont_reg_SAS_rep} follow from \cref{prop_cont_reg_SAS_rep, prop_findim_regular}, and having a Hankel matrix of finite rank follows from \cref{prop_findim_SAS_rep}.
Conversely, if $H$ has those three properties, then it is the output functional of a regular SAS-o $(\Xc,f,h)$ whose state map is jointly continuous by \cref{prop_cont_reg_SAS_rep}.
Although \cref{prop_findim_SAS_rep} guarantees that $H$ is also the output functional of a finite-dimensional stable SAS-o $(\Xc',f',h')$, it is a priori not clear that this SAS-o is the same as $(\Xc,f,h)$.
Looking at the proofs, however, we find that $\Xc$ and $\Xc'$ are both a closure of the affine span of $H_f(\US^-)$ in the vector space $\Xc_c$ from the proof of \cref{thrm_top_SAS_rep}.
In the proof of \cref{prop_cont_reg_SAS_rep}, the closure is taken with respect to a topology that is at least as fine as the topology used in the proof of \cref{prop_findim_SAS_rep}.
Thus, $\Xc \subseteq \Xc'$, and $\Xc$ is finite-dimensional.
\end{proof}

}

\bib{acm}{bibfile_FR}

\end{document}